\documentclass[11pt, oneside]{article}   	
\usepackage{geometry}                		
\usepackage{graphicx}				
\usepackage{amssymb}
\usepackage{amsmath}
\usepackage{amsthm}
\usepackage{harpoon}
\usepackage{accents}

\usepackage{tikz}  
\usepackage{float}
\restylefloat{table}
\usepackage{mathrsfs}
\usepackage{verbatim}
\usepackage{enumitem}  

\usetikzlibrary{positioning,chains,fit,shapes,calc}  

\newtheorem{theorem}{Theorem}
\newtheorem{lemma}{Lemma}
\newtheorem{definition}{Definition}

\newtheorem{remark}{Remark}

\newcommand{\ppp}{\[\begin{aligned}}
\newcommand{\ooo}{\end{aligned}\]}

\newcommand{\oo}{\mathcal{O}}

\begin{document}

\title{On periodic sequences arising from multiplying by powers of 3}
\author{Mario DeFranco}

\maketitle

\abstract{We define an operator $\mathcal{T}$ on $2$-adic numbers that corresponds to multiplying by 3. We show how this operator gives rise to another operator $\mathcal{E}$ which depends on an initial sequence $a$ and an ``offset" sequence $c$, and we prove that if $c$ is periodic, then so is $\mathcal{E}(a,c)$. Our proof constructs a certain deterministic finite automaton and then reduces to relations in the symmetric group on three objects. We also show how this operator $\mathcal{T}$ applies to the Boolean polynomial operator for the Collatz $3n+1$ problem defined in \cite{DeFranco CO}. Our proof also makes use of explicit formulas for $2$-adic addition, which also appear in Dai, Dai and Xu \cite{Dai}. }

\section{Introduction}

This paper continues the work of \cite{DeFranco CO} in which we define a Boolean polynomial operator that describes the Collatz $3n+1$ action (the accelerated version) on 2-adic numbers. In this paper we introduce the $\rho$-$\pi$ spanning set (Definition \ref{d rho pi}), which is a certain set of Boolean functions which span the vector space of the ring $R$ defined below. 
\begin{definition}
For indeterminates $x_1, x_2, \ldots$, let $I$ denote te ideal 
\[
I = \langle \{ x_1^2-x_1,x_2^2-x_2 \ldots, \} \rangle
\]
and let $R$ denote 
\[
R = \mathbb{F}_2[x_1,x_2, \ldots]/I.
\]
\end{definition} 
Elements of this $\rho$-$\pi$ set are indexed by finite binary sequences. This paper defines the action of multiplying by 3 on $\mathbb{Q}_2$ in terms of such sequences and expresses this action as an operator $\mathcal{T}$. We also consider an operator $\mathcal{P}$ and express the Collatz $3n+1$ operator as $\mathcal{P} \circ \mathcal{T}$. 

To define $\mathcal{T}$, we derive formulas for addition in $\mathbb{Q}_2$. We note Dai, Dai, and Xu found such formulas for general $p$-adic addition in \cite{Dai}.

We then consider iterations of $\mathcal{T}$ which lead us to the operator $\mathcal{E}$ which depends on an initial sequence $a$ and an ``offset" sequence $c$. The main result (Theorem \ref{t E c per}) is that if $c$ is periodic, then so is $\mathcal{E}(a,c)$, and we describe the structure and period of $\mathcal{E}(a,c)$. In particular, we use a DFA to express the elements of $\mathcal{E}(a,c)$.
 
 What is surprising is that such sequences generated by iterations of $\mathcal{T}$ appear to be the well-known sequences generated by iterations of the inverse Collatz operator; the first few sequences are 
 \begin{align*}
 &(1,0) \\ 
 &(1,1,1,0,0,0) \\ 
 &(1,1,1,1,0,1,0,0,1,0,0,0,0,1,0,1,1,0).\\ 
 \end{align*}

This would give an independent characterization of such sequences without reference to the inverse Collatz operator itself. Further proof or disproof of this phenomenon is listed under Further Work. 

\section{Formula for Multiplying by 3 in $\mathbb{Q}_2$}
For an integer $N$, let $a$ denote an ordered pair of sequences of the form
\[
a = ((a(i))_{i=0}^\infty, (a(-i))_{i=1}^\infty)
\]
with $a(i) \in R$, which we often wrote as 
\[
a = (a(i))_{i=-\infty}^\infty,
\]
 such that $a(i) =0$ for all $i <N$. Let $A_N$ denote the set of such sequences, and denote 
 \[
 A = \bigcup _{N=-\infty}^\infty A_N.
 \]
 Define a specialization $\sigma$ to be a mapping 
\[
\sigma \colon \{ x_i \colon 1 \leq i \leq n \} \rightarrow \{ 0,1 \} = \mathbb{F}_2. 
\]
Thus a $\sigma$ defines a mapping
\begin{align*}
\sigma \colon &A \rightarrow \mathbb{Q}_2\\
&a \mapsto \sum_{i=-\infty}^\infty \sigma(a(i))2^i
\end{align*}

Define mappings $e_, f_n \colon A \rightarrow A$ by 
\[
e_n(a)(i) = \begin{cases} a(n) \text{ if } i=n \\ 
0 \text{ otherwise}
\end{cases}
\]
\[
f_n(a)(i) = \begin{cases} a(i) \text{ if } i\leq n \\ 
0 \text{ otherwise}. 
\end{cases}
\]
\subsection{Formula for Addition in $\mathbb{Q}_2$}

\begin{definition} \label{d add en}
We define addition in $A$ to match addition in $\mathbb{Q}_2$ as follows. For 
\[
c = \sum_{i=-\infty}^\infty c(i)2^i \in \mathbb{Q}_2, c(i) \in \{ 0,1\},
\]
suppose $c(n+i) = 1$ for $1 \leq i \leq k$ for some $k \geq 0$ with $c(n+k+1)=0$. Consider 
then $c'=c+ \epsilon2^n$ for $\epsilon \in \{0,1\}$. If $\epsilon =0$, then $c'=c$. If $\epsilon \neq 0$ and $c(n)=1$, then $c=c'$ except for $c((n) = 1$. And if $\epsilon= c(n) = 1$, then   
$c=c'$ except $c'(n+i) \neq c(n+i)$ for $0\leq i \leq k+1$. Thus we define $a_1 + e_n(a_2)) \in A$ by
\begin{equation} \label{n=0}
(a_1 + e_n(a_2))(i)  = \begin{cases} a_1(i) &\text{ if } i<n \\ 
a_1(n) + a_2(n) &\text{ if } i=n\\ 
a_1(i) + a_1(n)a_2(n)\prod_{j=n+1}^{i-1}a_1(j) &\text{ if } i>n
\end{cases} 
\end{equation}
\end{definition} 

\begin{lemma} \label{l add en}
\[
\sigma(a_1 + e_n(a_2)) = \sigma(a_1)+ \sigma(e_n(a_2)).
\]
\end{lemma} 
\begin{proof} 
This is immediate from the motivating discussion in Definition \ref{d add en}.
\end{proof}

\begin{definition}
 
\label{d add}
Define the sequence $a_1+a_2$ by 
\[
(a_1+a_2)(i) = a_1(i) + a_2(i)+\sum_{l=1}^\infty T(i,l)
\]
where
\[
T(i,l) = a_1(i-l)a_2(i-l)\prod_{j=i-l+1}^{i-1} (a_1(j)+a_2(j)). 
\]
\end{definition} 

\begin{theorem} \label{t sigma add}
\[
\sigma(a_1+a_2) = \sigma(a_1)+ \sigma(a_2)
\]
\end{theorem}
\begin{proof} 
For $n \geq 0$ let $\alpha_{n}$ denote the result of the additions
\[
\alpha_{n}=(\ldots ((a_1+ e_{m}(a_2))+e_{m+1}(a_2) )+ \ldots )+ e_{m+n}(a_2)
\]
where assume $m <N$ for $a_2 \in A_N$. 
We will show that for a fixed $i$
\[
\lim_{n \rightarrow \infty} \alpha_n(i) = (a_1+a_2)(i)
\]
which implies the theorem statement. 

 We claim 
 \[
 \alpha_{n}(i) =  \begin{cases} 
 a_1(i)+ \sum_{l=1}^\infty T(i,l,n) \text{ if } i >m+n \\ 
 a_1(i)+ a_2(i)+\sum_{l=1}^\infty T(i,l) \text{ if } i \leq m+n \\  
 \end{cases}
 \]
where
\begin{align*} 
 T(i,l,n) &= a_1(m+n+1-l)a_2(m+n+1-l)\prod_{j=m+n-l+1}^{m+n} (a_1(j)+a_2(j)) \prod_{j=m+n+1}^{i-1} (a_1(j)) \text{ if } i >m+n \\ 
\end{align*}
 We use induction on $n$. The statement is true when $n=0$ by applying Definition \ref{d add en}. Assume it is true for some $n \geq 0$. Consider 
 \[
\alpha_{n+1}= \alpha_n + e_{m+n+1}(a_2). 
 \]
 We compute $ (\alpha_n + e_{n+1}(a_2))(i)$ using Definition \ref{d add en}.
 For $ i< m+n+1,$ $\alpha_{n}(i) = \alpha_{n+1}(i)$, so the statement is true in this case. At $i = m+n+1$,
 \begin{align*}
 (\alpha_n + e_{n+1}(a_2))(m+n+1) &=  \alpha_n(m+n+1) + a_2(m+n+1) \\ 
 &=   a_1(m+n+1)+ (\sum_{l=1}^\infty T(m+n+1,l,n))+ a_2(m+n+1) \\ 
 & = a_1(m+n+1)+ a_2(m+n+1) +\sum_{l=1}^\infty T(m+n+1,l),
 \end{align*}
 so the statement is true in this case. For $i >m+n+1$, by Definition \ref{d add en} 
 \begin{equation} \label{alpha n+1 i}
 \alpha_{n+1}(i) =  \alpha_{n}(i)+ a_2(m+n+1)\alpha_{n}(m+n+1)\prod_{j=m+n+2}^{i-1}  \alpha_{n}(j)
 \end{equation}
 We claim 
 \begin{equation} \label{j+1 cont}
  \alpha_{n}(j) \alpha_{n}(j+1) =  \alpha_{n}(j) a_1(j+1).
 \end{equation}
In the product 
\[
( a_1(j)+ \sum_{l=1}^\infty T(j,l,n) )(a_1(j+1)+ \sum_{l=1}^\infty T(j+1,l,n)),
\] 
for $l_1 \neq l_2$, 
\[
T(j,l_1,n)T(j+1,l_2,n) = 0
\]
because we have a factor of 
\[
a_1(k)a_2(k) (a_1(k)+ a_2(k)) = 0
\]
for some $k$. And since $T(j+1,l_2,n)  = T(j,l_2,n)a_1(j)$, we also have 
\[
(a_1(j) + T(j,l,n)) T(j+1,l,n)=0, 
\] 
 Thus the only term in the right factor that contributes is $a_1(j+1)$. This proves claim \eqref{j+1 cont}. 
 Equation \eqref{alpha n+1 i} becomes 
 \begin{align*}
  \alpha_{n+1}(i) &=  \alpha_{n}(i)+ a_2(n+1)\alpha_{n}(m+n+1)\prod_{j=m+n+2}^{i-1}  a_1(j)\\ 
  &= a_1(i) + \sum_{l=1}^\infty T(i,l,n)+ a_2(m+n+1)(a_1(m+n+1)+ \sum_{l=1}^\infty T(m+n+1,l,n))\prod_{j=m+n+2}^{i-1}  a_1(j)\\ 
  &= a_1(i)+ a_1(m+n+1)a_2(m+n+1)+ \sum_{l=1}^\infty T(i,l+1,n+1)\\ 
  &= a_1(i)+ \sum_{l=1}^\infty T(i,l,n+1)
 \end{align*}
 where we have used 
 \[
 T(i,l,n)+ T(n+1, l, n) a_2(m+n+1)\prod_{j=m+n+2}^{i-1}a_1(j) = T(i,l+1, n+1).
 \]
 This proves the induction step and completes the proof. 
 
 \end{proof}
 
 \subsection{The $\rho$ and $\pi$ basis for $R$}
 \begin{definition} \label{d rho pi}
For a finite sequence $\gamma = (\gamma(i))_{i=1}^k, \gamma(i) \in \{ 0,1\}$, an integer $n$ and $a \in A$, define the mapping $\rho_n(\gamma) \colon A \rightarrow R$ by
\[
\rho_n(\gamma) \colon a \mapsto \prod_{i=1}^k (\mathbf{1}(\gamma(i)=-1)+ a(n-k+i)) \in R.
\]
Also define the mapping $\pi_n(\gamma) \colon A \rightarrow R$
\[
\pi_n(\gamma) \colon a \mapsto \prod_{i=0}^\infty (1+ a(n-k-i))\prod_{i=1}^k (\mathbf{1}(\gamma(i)=-1)+ a(n-k+i)) \in R.
\]
which is a well-defined element of $R$ assuming $a \in A$. 
Let $\gamma^\infty$ denote the infinite sequence 
\[
\gamma^\infty = (\gamma^\infty(i))_{i=1}^\infty 
\]
such that 
\[
\gamma^\infty(i) = \gamma(j)
\]
if $i \equiv j \pmod k$. 
Let $\gamma^m$ denote the finite subsequence of $\gamma^\infty$ 
\[
\gamma^m = (\gamma^\infty(i))_{i=1}^m. 
\]

Let $\gamma_1$ denote the sequence 
\[
\gamma_1 = (1,-1).
\]

 \end{definition}

 \begin{definition}
 For $a \in A$, let $2^n a \in A$ denote the sequence defined by 
 \[
 2^n(a)(i) = a(i-n).
 \] 
 Let $\mathcal{T}(a)$ denote $a+2a$. 
 \end{definition} 
 
\begin{lemma} \label{l makelTermT}
\[
a(j)a(j+1)\prod_{i=j+1}^l (a(i)+a(i+1) )=  a(j)\prod_{i=j}^l (\mathbf{1}(i \equiv j+1 \pmod 2)+ a(i+1))
\] 
\end{lemma}
 \begin{proof}
 This is the same result as Lemma 3 in \cite{DeFranco CO} in different notation.  
 \end{proof}

 \subsection{Formula for multiplying by $3$}
 
\begin{lemma}\label{l t form}

\begin{align}
 \mathcal{T}(a)(i) =&\rho_{i}(1)(a)  \label{t form 1}\\ 
 &+  \rho_{i-1}(1)(a)  \label{t form 2} \\ 
 &+ \sum_{l=1}^\infty \rho_{i-1}(\gamma_1^l)(a). \label{t form 3}
 \end{align}
\end{lemma}
\begin{proof} 
This follows immediately from the definition of $\mathcal{T}$ and Lemma \ref{l makelTermT}. 
\end{proof}

\section{Relation to Collatz $3n+1$ operator}

\begin{definition} \label{d p}
Let $p(a)$ denote the sequence 
\[
p(a)(i) = \pi_i(1)(a).
\]
Let $\mathcal{P}(a)$ denote the sequence 
\[
\mathcal{P}(a) = p(a) + a.
\]
\end{definition} 

\begin{lemma} \label{l P op}
\[
\mathcal{P}(a)(i) = a(i) + \pi(a)(i)+ \sum_{l=1}^\infty \pi(a)(i-l)\prod_{j=i-l+1}^{i} a(j).
\]
\end{lemma}
\begin{proof} 
Since 
\[
a(j)\pi(a)(j+1)=0
\]
we have
\[
(a(j)(a(j+1)+ \pi(a)(j+1)) = a(j)a(j+1).
\]
By induction we get 
\begin{equation} \label{-1 prod}
a(i-l) \prod_{j=i-l+1}^{i-1} (a(j)+ \pi(a)(j))  = a(i-l) \prod_{j=i-l+1}^{i-1} a(j).
\end{equation}
By Definition \ref{d add}, we have 
\begin{align*}
P(a)(i)  &= a(i) + \pi(a)(i) + \prod_{l=1}^{\infty} \pi(a)(i-l)a(i-l) \prod_{j=i-l+1}^{i-1} (a(j)+ \pi(a)(j) \\ 
&= a(i) + \pi(a)(i) + \prod_{l=1}^{\infty} \pi(a)(i-l) a(i-l)\prod_{j=i-l+1}^{i-1} a(j) \\ 
&= a(i) + \pi(a)(i) + \prod_{l=1}^{\infty} \pi(a)(i-l) \prod_{j=i-l+1}^{i-1} a(j). 
\end{align*}
This completes the proof. 
\end{proof}

\begin{definition} \label{d C Op} 
Define the operator $\oo(a)$ to be 
\[
\oo(a) = \mathcal{P}(\mathcal{T}(a)).
\]
\end{definition}






\section{The Operator $\mathcal{E}$}

\begin{definition} \label{d eta T M E}
Let $\eta$ denote the sequence 
\[
\eta = (1,(1,-1)^\infty).
\]
Given sequences $a, c \in A$, and integer $n$, let $T_1(a,n), T_2(a,n)\in R$ denote 
\begin{align*}
T_1(a,n) &= \sum_{k=1}^\infty \rho_{n-1}(\eta^k)(a) \\
T_2(a,n) &= \sum_{k=1}^\infty \rho_{n-1}(\eta^{2k})(a). 
\end{align*}

Let $\mathcal{M}(a,w,n) \in A$ denote the sequence  
\[
M(a,w, n)(i) = \begin{cases} a(i) &\text{ if $i <n$} \\ 
c(n)+ T_1(a,n)  &\text{ if $i =n$} \\ 
0 &\text{ if $i >n$}.
\end{cases}  
\]

Then define for integer $r \geq 0$ $\mathcal{E}(a,w,n, r) \in A$ by 

\begin{align*}
\mathcal{E}(a,c,n,0) &= a \\ 
\mathcal{E}(a,c,n,r+1) &= \mathcal{M}(\mathcal{E}(a,c,n,r),c, n+r). 
\end{align*}

Let $\mathcal{E}(a,c,n)$ denote $\mathcal{E}(a,c,n,\infty)$.  

Let $\vec{0} \in A$ denote the sequence consisting of all 0's. 
\end{definition}

\begin{remark} \label{r n 0}
Without loss of generality, we assume that $n=0$ for the $n$ in Definition \ref{d eta T M E}. 
\end{remark}

\begin{lemma} \label{l T 0}
For $a \in A$ and integer $n$,
\[
T_1(a,0)T_2(a,0)=0.
\]
\end{lemma} 

\begin{proof}
 We have 
 \[
 \rho_{n-1}(\eta^1)(a)  T_2(a,0) = T_2(a,0) 
\]
and for $k \geq 1$
 \[
 \rho_{-1}(\eta^{2k})(a)  T_2(a,0) =   \rho_{-1}(\eta^{2k})(a)
\]
 \[
 \rho_{-1}(\eta^{2k+1})(a)  T_2(a,0) =  0.
\]
 Summing these contributions yields 0. This completes the proof. 
\end{proof}

\begin{lemma} \label{l T1+T2}
For $a \in A$, 
\[
\sum_{k=1}^\infty \rho_{-1}(\eta^{2k})(a)T_2(a,0)+ \rho_{-1}(\eta^{2k-1})(a)T_1(a,0)  = T_1(a, 0)+ T_2(a, 0)
\]
\end{lemma}
\begin{proof} 
We have 
\begin{align*}
\rho_{-1}(\eta^1)(a) T_1(a, 0)&=  a(-1)+ T_2(a,0) 
\end{align*}
and for $k \geq 1$

\begin{align*}
\rho_0(\eta^{2k})(a)T_2(a,0) &=  \rho_0(\eta^{2k})(a),
\end{align*}
\begin{align*}
\rho_0(\eta^{2k+1})(a)T_1(a,0) &=  \rho_0(\eta^{2k+1})(a).
\end{align*}
 Summing these contributions yields $T_1(a,0)+T_2(a,0)$. This completes the proof. 
\end{proof}

\begin{lemma} \label{l E 2 per}
 The sequence 
 \[
( \mathcal{E}(a,\vec{0},0)(i))_{i=0}^\infty
 \]
 is 2-periodic with 
 \[
 \mathcal{E}(a,\vec{0},0)(i) = \begin{cases} T_1(a,0) &\text{ if $i \equiv 0 \pmod 2$} \\ 
T_2(a,0)  &\text{ otherwise}. 
\end{cases}  
 \]
\end{lemma}
\begin{proof}
 Note
\[
\mathcal{E}(a,c,0,r+1)(r) = \mathcal{E}(a,c,0)(r).
\]
By definition 
\[
\mathcal{E}(a,\vec{0},0,1)(0) = T_1(a,0).
\]
 This proves the lemma statement for $i=0$.
  
We next show that 
\[
\mathcal{E}(a,\vec{0},0,2)(1) = T_2(a,0).
\]

We have 
\begin{align*}
\rho_{0}(\eta^1)(\mathcal{E}(a,\vec{0},0,1))&=   T_1(a,0), 
\end{align*}

\begin{align*}
\rho_{0}(\eta^2)(\mathcal{E}(a,\vec{0},0,1))&=   a(-1)T_1(a,0)\\ 
&= a(-1)+ T_2(a,0),
\end{align*}
and for $k \geq 3$

\begin{align*}
\rho_{0}(\eta^k)(\mathcal{E}(a,\vec{0},0,1))&=  \rho_{-1}(\eta^{k-1})(a) (\mathbf{1}(k \equiv 1 \pmod 2)+ T_1(a,0)) \\ 
&= \rho_{-1}(\eta^{k-1})(a).
\end{align*}

 This proves the lemma statement for $i=1$. 
 
Now we apply induction on $i$. Assume that the lemma statement is true for all $i$, $0 \leq i \leq r$ for some $r \geq 1$. Then by definition

\[
\mathcal{E}(a,\vec{0},0,r+2)(r+1) = \sum_{k=1}^\infty \rho_{r}(\eta^k)(\mathcal{E}(a,\vec{0},0,r+1)).
\]
 
 By the induction hypothesis 
 \begin{equation} \label{rho k=1}
  \rho_{r}(\eta^1)(\mathcal{E}(a,\vec{0},0,r+1)) = 
  \begin{cases} T_1(a,0) &\text{ if $r \equiv 0 \pmod 2$} \\ 
T_2(a,0)  &\text{ otherwise}. 
\end{cases}  
 \end{equation}
 
 Also by the induction hypothesis, for $2 \leq k  \leq r+1$,  
 \[
 \rho_{r}(\eta^k)(\mathcal{E}(a,\vec{0},0,r+1))=0
  \]
 because the left side has a factor of $T_1(a,0)T_2(a,0)$ which is equal to 0 by Lemma \ref{l T 0}. For $k > r+1$, 
 \[
 \rho_{r}(\eta^k)(\mathcal{E}(a,\vec{0},0,r+1))  =  \rho_{-1}(\eta^{k-r-1})(a) \prod_{j=1}^{r+1} \mathbf{1}(j \equiv k+1 \pmod 2) + T_{j \pmod 2}(a,0)) 
 \]
 also by induction hypothesis, and Lemma \ref{l T 0} implies that 
 \[
 \prod_{j=1}^{r+1} \mathbf{1}(j \equiv k+1 \pmod 2) + T_{j \pmod 2}(a,0))  =   
 \begin{cases} T_1(a,0) &\text{ if $k \equiv 1 \pmod 2$} \\ 
T_2(a,0)  &\text{ otherwise}. 
\end{cases}  
 \]
 Summing over $k >r+1$ thus yields
 \[
 \sum_{l=1}^\infty \rho_{-1}(\eta^{2l})(a)T_2(a,0)+ \rho_{-1}(\eta^{2l-1})(a)T_1(a,0) 
 \]
 which is equal to $T_1(a,0)+ T_2(a,0)$ by Lemma \ref{l T1+T2}. Combining this with the contribution \eqref{rho k=1} proves the induction step. This completes the proof. 
\end{proof}

\begin{definition}
Let $c$ be an arbitrary sequence, and let $c_n$ denote the sequence 
\[
c_n(i) = \begin{cases}
c(i) &\text{ if $i<n$} \\ 
0 &\text{ otherwise}.
\end{cases}
\] 
For integer $r \geq 0$, define $A_r$ and $B_r \in R$ by
\begin{align*}
A_r = \mathcal{E}(a,c_r,0,r+1)(r+2k)\\
B_r = \mathcal{E}(a,c_r,0,r+1)(r+2k+1)
\end{align*}
for integer $k \geq 0$. 
Note that $(\mathcal{E}(a,c_r,0,r+1)(r+i))_{i=0}^\infty$ is a 2-periodic sequence by Lemma \ref{l E 2 per}. 
\end{definition}

\begin{remark} 
Let $c$ be an arbitrary sequence. Then 
\[
\mathcal{E}(a,c,0,r+1)(r) = A_r+c(r).
\]
\end{remark}
\subsection{Recurrence relation for $\mathcal{E}$}

\begin{theorem} \label{t AB rec}
\begin{align}
A_{r+1} &= c(r)+ c(r)A_r+ B_r  \label{A_r rec}\\ 
B_{r+1}  &= c(r)(A_r+B_r)+A_r \label{B_r rec}
\end{align} 
with $A_0 = T_1(a,0), B_0 = T_2(a,0)$. 
\end{theorem}

\begin{proof}
Define the sequence $b$ by 
\[
b(i) = \begin{cases} 
\mathcal{E}(a,c,0,r+1)(r+i) &\text{ if } i< 0  \\ 
0&\text{ otherwise}.
\end{cases}
\] 
Then 
\begin{align*}
A_{r} &= T_1(b,0)\\ 
B_r &= T_2(b,0)
\end{align*}
and 
\begin{align*}
A_{r+1} =& T_1(b,0)+ c(r) \\ 
 &+ b(-1)(T_1(b,0) + c(r))\\ 
 &+ b(-2)b(-1)(1+ T_1(b,0) + c(r)) \\ 
 &+b(-3)b(-2)(1+ b(-1))(T_1(b,0) + c(r))\\ 
 &+ b(-4)b(-3)(1+ b(-2))b(-1) (1+T_1(b,0) + c(r))\\ 
 &+\ldots
\end{align*}

The terms with a factor of $c(r)$ thus contribute  
\begin{align*}
&c(r) + c(r)T_1(b,0)\\
=&c(r)+ c(r)A_r
\end{align*}
and the terms with no $c(r)$ contribute $B_r$ by construction. 
This proves that equation \eqref{A_r rec}. 

Now
\begin{align*}
B_{r+1} =& b(-1)(T_1(b,0)+ c(r)) \\ 
 &+ b(-3)b(-2)(1+b(-1))T_1(b,0) + c(r))\\ 
 &+ b(-5)b(-4)(1+b(-3))b(-2)(1+b(-1))( T_1(b,0) + c(r)) \\ 
 &+b(-7)b(-6)(1+b(-5))b(-4)(1+b(-3))b(-2)(1+b(-1))( T_1(b,0) + c(r))\\ 
&+\ldots
\end{align*}
The terms with a factor of $c(r)$ thus contribute 
\begin{align*}
&c(r)(T_1(b,0)+ T_2(b,0))\\ 
=& c(r)(A_r+B_r)
\end{align*}
and the terms with no $c(r)$ contribute $A_r$ by construction. This proves equation \eqref{B_r rec} and completes the proof. 
\end{proof}

\subsection{The DFA formulation}

\begin{definition} \label{d DFA}

Let $c = (c(i))_{i=1}^\infty$ denote an arbitrary sequence of elements in $R$ and let $a \in A$. Let $F(a)$ denote the following DFA:

\vspace{ 1 cm} 
\begin{center}
\begin{tikzpicture}[scale=0.2]
\tikzstyle{every node}+=[inner sep=0pt]
\draw [black] (52.1,-17.8) circle (3);
\draw (52.1,-17.8) node {$X$};
\draw [black] (52.1,-17.8) circle (2.4);
\draw [black] (67,-39.9) circle (3);
\draw (67,-39.9) node {$Z$};
\draw [black] (36.5,-39.9) circle (3);
\draw (36.5,-39.9) node {$Y$};
\draw [black] (36.5,-39.9) circle (2.4);
\draw [black] (38.4,-7) circle (3);
\draw (38.4,-7) node {$start_1$};
\draw [black] (21.9,-28.4) circle (3);
\draw (21.9,-28.4) node {$start_2$};
\draw [black] (49.7,-51.1) circle (3);
\draw (49.7,-51.1) node {$start_3$};
\draw [black] (53.78,-20.29) -- (65.32,-37.41);
\fill [black] (65.32,-37.41) -- (65.29,-36.47) -- (64.46,-37.03);
\draw (60.16,-27.51) node [right] {$1$};
\draw [black] (65.32,-37.41) -- (53.78,-20.29);
\fill [black] (53.78,-20.29) -- (53.81,-21.23) -- (54.64,-20.67);
\draw [black] (50.37,-20.25) -- (38.23,-37.45);
\fill [black] (38.23,-37.45) -- (39.1,-37.08) -- (38.28,-36.51);
\draw (43.71,-27.48) node [left] {$c$};
\draw [black] (38.23,-37.45) -- (50.37,-20.25);
\fill [black] (50.37,-20.25) -- (49.5,-20.62) -- (50.32,-21.19);
\draw [black] (36.733,-42.879) arc (32.19859:-255.80141:2.25);
\draw (33.04,-46.68) node [below] {$1$};
\fill [black] (34.28,-41.9) -- (33.33,-41.9) -- (33.87,-42.75);
\draw [black] (69.693,-41.195) arc (92.04704:-195.95296:2.25);
\draw (72.11,-45.71) node [below] {$c$};
\fill [black] (67.61,-42.83) -- (67.14,-43.64) -- (68.14,-43.61);
\draw [black] (40.76,-8.86) -- (49.74,-15.94);
\fill [black] (49.74,-15.94) -- (49.43,-15.05) -- (48.81,-15.84);
\draw (35.72,-12.9) node [below] {$T_{\mathrm{odd}}(a)$};
\draw [black] (24.26,-30.26) -- (34.14,-38.04);
\fill [black] (34.14,-38.04) -- (33.82,-37.16) -- (33.21,-37.94);
\draw (19.28,-34.65) node [below] {$T_{\mathrm{even}}(a)$};
\draw [black] (47.41,-49.16) -- (38.79,-41.84);
\fill [black] (38.79,-41.84) -- (39.07,-42.74) -- (39.72,-41.98);
\draw (44.11,-45.01) node [above] {$1$};
\end{tikzpicture}
\end{center}
\vspace{ 1 cm}


The accept states are $X$ and $Y$. For an integer $n\geq 0$, let $w$ denote a word that corresponds to a path through $F$ (not necessarily accepted), so
\[
w = w_0 w_1 \ldots w_n
\]
 where $w_0$ is one of the three labels of the start edges, and $w_i \in \{ 1,c\} $. Let $W_n$ denote the set of all such words. Let $\mu$ 
 
 \begin{align*} 
 \mu  \colon &W_n \rightarrow R \\ 
                   & \prod_{i=0}^{n}w_i \mapsto w_0 \prod_{i=1}^n \nu_i  
   \end{align*} 
where 
\[
\nu_i = \begin{cases} 1 &\text{ if } w_i =1 \\ 
c(i-1) &\text{ otherwise}
\end{cases}
\]
and where we identify $w_0$ with an element of $R$. Let $X_n$ denote the set of words in $W_n$ that correspond to paths that end at state $X$, and let $Z_n$ denote the set of words in $W_n$ that correspond to paths that end at state $Z$. Let $Y_n$ denote the set of words in $W_n$ that correspond to paths that end at state $Y$ excluding the path that starts the at the 1-edge into $Y$ and then consists of all 1-loops into $Y$. 
\end{definition}

\begin{theorem} \label{t E AB}
For $r \geq 1$, 

\[
A_r = \sum_{w \in X_r \cup Y_r} \mu(w)
\]
\[
B_r = \sum_{w \in Y_r \cup Z_r} \mu(w)
\]
\[
\mathcal{E}(a,c,0,r+1)(r) = c(r) + A_r.
\] 

\end{theorem}
\begin{proof}
We use induction on $r$. The statement is true for $r=1$ by Theorem \ref{t AB rec}. Assume the statement is true for some $r \geq 1$. Applying induction hypothesis to Theorem \ref{t AB rec}, we thus have to prove 

\begin{align}
\sum_{w \in X_{r+1} \cup Y_{r+1}} \mu(w) = c(r)+ c(r)\sum_{w \in X_r \cup Y_r} \mu(w)+ \sum_{w \in Y_r \cup Z_r} \mu(w) \label{xyz A} \\ 
\sum_{w \in Y_{r+1} \cup Z_{r+1}} \mu(w) =  c(r)(\sum_{w \in X_r \cup Y_r} \mu(w))+ \sum_{w \in Y_r \cup Z_r} \mu(w))+\sum_{w \in X_r \cup Y_r} \mu(w). \label{xyz B} 
\end{align}

Since we are working over $\mathbb{F}_2$, equation \eqref{xyz B} simplifies to 
\begin{equation} 
\sum_{w \in Y_{r+1} \cup Z_{r+1}} \mu(w) =  c(r)\sum_{w \in X_r \cup Z_r} \mu(w)+\sum_{w \in X_r \cup Y_r} \mu(w). \label{xyz B 2}  
\end{equation}

Equations \eqref{xyz A} and \eqref{xyz B 2} are implied by the equations 
\begin{align}
\sum_{w \in X_{r+1}} \mu(w) = c(r)+ c(r) \sum_{w \in Y_{r}} \mu(w)+ \sum_{w \in Z_{r}} \mu(w) \label{cr term}\\ 
\sum_{w \in Y_{r+1}} \mu(w) =  c(r) \sum_{w \in X_{r}} \mu(w)+ \sum_{w \in Y_{r}} \mu(w) \nonumber \\ 
\sum_{w \in Z_{r+1}} \mu(w) = c(r) \sum_{w \in Z_{r}} \mu(w)+ \sum_{w \in X_{r}} \nonumber \mu(w)
\end{align}

which come from taking one edge out from each state. The $c(r)$ term in line \eqref{cr term} corresponds to the path that starts from the 1-edge into $Y$, takes $r$ loop edges, and then takes the edge into $X$. This completes the proof. 
\end{proof}

\subsection{Proof of periodicity}

\begin{definition} \label{d sets odd}
In the DFA, the label $c$ takes the state $X$ to $Y$, $Y$ to $X$, and $Z$ to $Z$. Thus we view the label $c$ as a permutation of the states, and denote it by $\sigma_{xy}$. Likewise we view the label $1$ as the permutation $\sigma_{xz}$. In this way, a word that consists of the symbols $1$ and $c$ corresponds to a permutation of the set $\{ X,Y,Z\}$. Let $t$ denote the permutation 
\[
t = \sigma_{xy} \sigma_{xz}.
\]

Let $n$ be an odd positive integer. Suppose $u = u_1\ldots u_{3n}$ is a word with $u_i \in \{ 1,c\}$. Let $U_n$ denote the set of all such words. We describe an equivalence relation $\sim$ on $U_n$. Consider the sets of sequences 
\begin{align*}
S_1 = \{(c,c,c), (c,1,1) \} \\ 
S_2 = \{(1,c,c), (c,c,1) \} \\ 
S_3 = \{(1,c,1), (c,1,c) \} 
\end{align*}
We say that $u \sim v$ if there exists some indices $i, 1\leq i \leq n$ and $j, 1 \leq j \leq 3$ such that both sequences 
\[
(u_i, u_{i+n}, u_{i+2n}) \text{ and } (v_i, v_{i+n}, v_{i+2n})  \in S_j
\]
and $u_k = v_k$ for $k \notin \{i, i+n, i+2n\}$. We then extend $\sim$ transitively.
Let $C(u) \subset U_n$ denote the equivalence class of $u$. 
Let $f_j(u)$ denote the the number of indices $i$ such that 
\[
(u_i, u_{i+n}, u_{i+2n}) \in S_j.
\]
\end{definition}

\begin{lemma} \label{l c order odd}
For $u \in U_n$ with $n$ odd, we have
\[
|C(u)| = 2^{f_1(u)+f_2(u)+f_3(u)}.
\]
In particular, $|C(u)|$ is odd (in fact equal to 1) if and only if $u_i = 1$ for $1 \leq i \leq 2n$. 
\end{lemma} 
\begin{proof}
This follows from 
\[
|C(u)| =\prod_{j=1}^3 |S_j|^{f_j(u)}.
\]
And if $u_i = 1$ for $1 \leq i \leq 2n$, then $u \notin S_j$ for any $j$. This completes the proof. 
\end{proof}

\begin{lemma} \label{l S3 rel}

\[
\sigma_{xy}^2 = \sigma_{xz}^2 = e
\]
where $e$ denotes the identity permutation. 
\begin{equation} \label{braid} 
\sigma_{xy} \sigma_{xz} \sigma_{xy} = \sigma_{xz} \sigma_{xy}\sigma_{xz}
\end{equation}

For an integer $m$, 

\begin{equation} \label{kn rel}
\sigma_{xy} t^m \sigma_{xy}^{-1} = \sigma_{xz} t^m \sigma_{xz}^{-1}
\end{equation}

\end{lemma} 
\begin{proof}
Straightforward from properties of the symmetric group on three objects. 
\end{proof}

\begin{theorem} \label{t same odd}
Suppose $u \in U$ and $|C(u)|>1$. Then all the words in $C(u)$ correspond to the same permutation. 
\end{theorem}
\begin{proof} 
Suppose $u,v \in C(u)$. Without loss of generality, we assume the differing subsequences for $u$ and $v$ both lie in either $S_1,S_2$ or $S_3$. 
Thus we have
\begin{align*}
u &= w u_i g u_{i+n} h u_{i+2n}q \\ 
v &= w v_i g v_{i+n} h v_{i+2n}q
\end{align*}
where $g,h$ are each words of length $2l$ for some integer $l$. Therefore we may write $g$ and $l$ as products of pairs of the form 
\[
11,\,\,\, 1c,\,\,\,c1,\,\,\,cc.
\]
Now $11$ and $cc$ correspond to the identity permutation, and $c1$ corresponds to $t$ and $1c$ to $t^{-1}$. Thus $g$ and $h$ correspond to some powers of $t$. We conjugate the $u_{i+jn}, v_{i+jn}$ across $f$ and $g$ for $0 \leq j \leq 2$ by Lemma \ref{kn rel} we see that $u=v$ as permutations if and only if 
\[
\prod_{j=0}^2 u_{i+jn} = \prod_{j=0}^2v_{i+jn}
\]
as permutations. We thus check the finitely many possibilities for each case $S_1,S_2,S_3$ using the relations in Lemma \ref{l S3 rel}. For example, in case $S_1$: 
\[
u_i=u_{i+n}=u_{i+2n}=v_{i}=c
\]
and 
\[
v_{i+n} = v_{i+2n}=1. 
\]
Thus we check 
\[
ccc = c11.
\]

And in case $S_3$: 
\[
u_{i+n}=v_{i}=v_{i+2n}=c
\]
and 
\[
v_{i+n}=u_{i}=u_{i+2n}=1.
\]
We check 
\[
1c1=c1c.
\]
Case $S_2$ is similar. This completes the proof. 
\end{proof} 

\begin{definition} \label{d sets even}
Let $n$ be an even positive integer. Suppose $u = u_1\ldots u_{4n}$ is a word with $u_i \in \{ 1,c\}$. Let $U_n$ denote the set of all such words. We describe an equivalence relation $\sim$ on $U_n$. Consider the sets of sequences 
\begin{align*}
R_1 &= \{(c,c,c,c), (c,1,1,1), (1,c,1,1), (1,1,c,1 \} \\ 
R_2 &= \{(c,c,c,1), (c,c,1,c), (c,1,c,c), (1,c,c,c) \} \\ 
R_3 &= \{(c,c,1,1), (c,1,c,1), (1,c,c,1), (c,1,1,c), (1,c,1,c), (1,1,c,c) \} 
\end{align*}
We say that $u \sim v$ if there exists some indices $i, 1\leq i \leq n$ and $j, 1 \leq j \leq 3$ such that both sequences 
\[
(u_i, u_{i+n}, u_{i+2n}, u_{i+3n}) \text{ and } (v_i, v_{i+n}, v_{i+2n}, v_{i+3n})  \in R_j
\]
and $u_k = v_k$ for $k \notin \{i, i+n, i+2n\}$. We then extend $\sim$ transitively.
Let $C(u) \subset U$ denote the equivalence class of $u$. 
Let $g_j(u)$ denote the the number of indices $i$ such that 
\[
(u_i, u_{i+n}, u_{i+2n}, u_{i+3n}) \in R_j.
\]
\end{definition}

\begin{lemma} \label{l c order even}
For $u \in U_n$ with $n$ even, we have
\[
|C(u)| = 4^{g_1(u)+g_2(u)}6^{f_3(u)}.
\]
In particular, $|C(u)|$ is odd ( and in fact 1) if and only if $u_i = 1$ for $1 \leq i \leq 3n$. 
\end{lemma} 
\begin{proof}
This follows from 
\[
|C(u)| =\prod_{j=1}^3 |R_j|^{g_j(u)}.
\]
And if $u_i = 1$ for $1 \leq i \leq 3n$, then $u \notin R_j$ for any $j$. This completes the proof. 
\end{proof}

\begin{theorem} \label{t same even}
Suppose $u \in U$ and $|C(u)|>1$. Then all the words in $C(u)$ correspond to the same permutation. 
\end{theorem}

\begin{proof} 
Suppose $u,v \in C_0(u)$. Without loss of generality, we assume the differing subsequences for $u$ and $v$ both lie in either $R_1,R_2$ or $R_3$. 
Thus we have
\begin{align*}
u &= p u_i f w_1u_{i+n}g w_2u_{i+2n}h w_3u_{i+3n}q \\ 
v &= p v_i f w_1 v_{i+n} g w_2v_{i+2n}h w_3v_{i+3n}q
\end{align*}
where by the same reasoning in Theorem \ref{t same odd}, $f,h,g$ are powers of $t$ (using that fact that $n$ is now even) and $w_j \in \{ 1,c\}$. Thus 
\[
w_j u_{i+jn} \text{ and } w_j u_{i+jn} 
\]
are also powers of $t$. Conjugating these elements across $f,g,h$, we obtain that $u$ and $v$ correspond to the same permutation if and only if 
\[
\prod_{j=1}^3 w_j u_{i+(j-1)n} = \prod_{j=1}^3 w_j v_{i+(j-1)n}
\]
as permutations. We thus check all eight possible choices for the $w_j$ in each of the cases $R_1, R_2$ and $R_3$ to verify equality. This completes the proof.  
\end{proof}

\begin{theorem} \label{t E c per}

Let $c = (c(i))_{i=0}^\infty$ be an $n$-periodic sequence. Then the sequence 
 \[
( \mathcal{E}(a, c,n)(i))_{i=n}^\infty
 \]
 is L(n)-periodic with 
 \[
 L(n) = 
 \begin{cases} 2n \text{ if } n \equiv 1 \pmod 2 \\ 
 3n \text{ if } n \equiv 0 \pmod 2 \\ 
 \end{cases}
 \]
 and 
  \[
\mathcal{E}(a,c,0,r+1)(r) = A_{K(r,n)}+c(r).
\]
with $0 \leq K(r,n) \leq L(n)-1$ and $K(r,n) \equiv r \pmod L(n)$.
 \end{theorem}
\begin{proof}
 From Theorem \ref{t E AB}, it is sufficient to prove that 
 \[
A_{K(r,n)} = A_r
 \]
 for all $r \geq L(n)$. Since $A_r$ is determined by $X_r,Y_r$ and $Z_r$, which are determined by $X_{r-1},Y_{r-1}$ and $Z_{r-1}$, it is sufficient to prove that 
 \begin{equation} \label{XLn}
 X_{n+L(n)} = X_n, \,\,\,\, Y_{n+L(n)} = Y_n,  \,\,\,\,Z_{n+L(n)} = Z_n. 
 \end{equation}
 Theorems \ref{t same odd} and \ref{t same even} show that if $w = w_0 u\in W_(L(n))$ corresponds to a path that ends in state $Q$, then all paths corresponding to words $w_0 v$ with $v \in C(u)$ also end at state $Q$. By Lemmas \ref{l c order odd} and \ref{l c order even}, the orders of the sets $C(u)$ are odd ( and equal to 1) if and only if the word $u$ has its first $L(n) -n$ symbols all equal to 1. This implies equations \eqref{XLn}. This completes the proof.   
\end{proof}

\section{Further work}

\begin{itemize} 

\item  The sequence of periodic sequences starting with the sequence $(1,0)^\infty$.

Starting with $a=0$ and the sequence $c=(1,0)^\infty$, the operator $\mathcal{E}$ then outputs the sequence 
\[
(1,1,1,0,0,0)^\infty.
\]
Using this as $c$ then gives 
\[
(1,1,1,1,0,1,0,0,1,0,0,0,0,1,0,1,1,0)^\infty.
\]
These are also the sequences that arise from applying the inverse of the Collatz operator to a power of 2. Prove whether every such sequence obtained comes from successively applying the inverse of the Collatz operator to a power of 2. 

\item See how the operatpr $\mathcal{E}$ behaves when change the sequence $(1,(1,-1)^\infty)$ to  another possibly periodic sequence. 

\item See if there are analogues for multiplying by numbers besides $3$. 

\end{itemize}

The following further work topics pertain more generally to the Boolean polynomial technique which may also use the $\rho$-$\pi$ basis. 

\subsection{Multiplication formulas}

Obtain a formula for multiplying two arbitrary real numbers in base-2. Then find formula for multiplying $n$ real numbers and infinitely many real numbers, assuming almost all are equal to 1. 
 
\subsection{Twin primes} 

Start with some integers 
\[
S_1 = \{ k_i \colon 1 \leq i \leq m\}
\]
 with each greater $k_i> 1$ and $m \geq 2$. Define $M_0=1$ and 
\[
M_1 = \prod_{i=1}^m k_i.
\]

We construct a sequence of composite integers $M_i$, two sequences of subsets $A_i,S_i \subseteq \mathbb{Z}$ and a sequence of functions $h_i$ such that
\[
h_i(\sigma(x)) = 
\begin{cases} 
1 \text{ if $x$ is prime and }  M_i < x < M_{i+1}\\ 
0 \text{ otherwise}.
\end{cases}
\]
The aim is to see whether the sequence $M_i$ grows sufficiently fast such that there is at least one ``twin-prime analogue" in each interval $[M_i, M_{i+1}]$. Let $P$ denote the set of primes. 
Define 
\[
A_1 = [1,M_1]\backslash S_1
\]
and 
\[
B_1 = A_1\backslash  (\mathbb{N}S_1)
\]
where $ \mathbb{N}S_1$ denotes the set 
\[
 \mathbb{N}S_1 = \{ r x \colon r \in \mathbb{Z}, r \geq 1, x \in S_1\}.
\]

\begin{align*}
M_{i+1} &= M_i \prod_{b \in B_i} b\\
A_{i+1} &= \{ b + r M_i \colon b \in B_i, 0 \leq r <\frac{M_{i+1}}{M_i} \} \\
B_{i+1} &= A_{i+1} \backslash (\mathbb{N}(B_i \backslash\{1\}))
\end{align*}
By construction an integer in $[M_i, M_{i+1}]$ that is not in $A_{i+1}$ is composite. 

Define a \emph{twin analogue} to be a pair of integers $(n_1, n_2)$ of the form 
\[
(n_1, n_2) = (rM_1-t_1, rM_1+t_2)
\]
 for some positive integers $r, t_1, t_2$ such that $n_1 \in A_i \cup A_{i+1}, n_2 \in A_{i+1}$ for some $i$; $t_2-t_1<M_1$, $t_2 \notin \mathbb{N}S_1$ and $M_1 -t_1 \notin \mathbb{N}S_1$. Define a \emph{twin-prime analogue} to be twin-analogue $(n_1, n_2)$ such that both $n_1, n_2$ are prime. Thus when $m=2$ and $\{k_1, k_2\} = \{ 2,3\}$ the twin-prime analogues become twin-primes. 

We say that a twin-analogue $(n_1, n_2)$ is in the interval $[M_i, M_{i+1}]$ if $n_2 \in [M_i, M_{i+1}]$. A Boolean function $h_i(k_1, \ldots, k_m)$ can be constructed which is equal to one exactly when there is at least one twin-analogue in $B_{i+1}\cap [M_i,M_{i+1}]$. Likewise a function $\overline{h}_i(k_1, \ldots, k_m)$ can be constructed which is equal to one exactly when there is at least one twin-prime analogue in $B_{i+1}\cap [M_i, M_{i+1}]$. Thus it would be interesting to see which values of $i$ and $k_j$ result in a 1. 
 
 We could also modify the above construction by inserting another sieving step to ensure that $B_i$ consists of only 1 and primes. 



\subsection{Diophantine equations} 
Use multiplication formulas in base-2 to express a Diophantine equation into a system of equations involving Boolean variables, whose solution set can then be explored, with solution set in $\mathbb{Z}$ or $\mathbb{Z} / n \mathbb{Z}$. 
\subsection{Odd perfect numbers}

For each $n$, a Boolean function $v_n$ can be constructed using the functions $f_j$ and $g_j$ that is identically equally to 0 if and only there are no odd perfect numbers in $[1, 2^n-1]$. This is similar to the functions constructed for the Union-Closed Conjecture in \cite{DeFranco UC}. 

\subsection{Weil conjectures}

Given a $\mathbb{Z}$-variety $V$, a prime $p$ and a positive integer $n$, we can construct a Boolean polynomial function that $N(V, p, n)$ which is the number of $\mathbb{F}_{p^n}$ points in $V$. We can construct $N(V, p, n)$ as follows. Given a degree $n$ monic polynomial $f(x)$, we can first construct the function $M(V,  p, f)$ which is the number of points of $V$ over $\mathbb{F}_p(x)/\langle f(x) \rangle$. $M(V,  p, f)$ is constructed by summing over all values of $\mathbb{F}_p(x)/\langle f(x) \rangle$. Then we construct a Boolean function $C(p,f)$ which gives 1 iff $f$ is irreducible over $\mathbb{F}_p$. This may be constructed for example by using the Boolean function giving the remainder after polynomial division by a polynomial $g$ of degree less than $n$ and then multiplying over all $g$. Then 
\[
N(V,p,n) = \frac{\sum_f M(V,p,f) C(p,f)}{\sum_f C(p,f)}.
\]
Analyze this formula to see if it can be used to prove any of the Weil conjectures. 

\subsection{Erd\H{o}s-Turan conjecture on arithmetic progressions}

Use the Boolean polynomial function that gives the base-2 expansion of $\frac{1}{n}$ to construct the base-2 expansion of the formal sum 
\[
S=\sum_{n \geq 1} \frac{x_n}{n}
\]
for Boolean indeterminates $x_n$. See if the premise and conclusion of the conjecture can be expressed using Boolean polynomials. For example, construct a function $f_k$ for there being no  arithmetic progressions of length $>k$. Then we can check if $f_k$ times the $d$-th digit of $S$ is identically zero for sufficiently large $d$. 

\subsection{Boolean polynomial characteristic function for primes}

Construct a Boolean polynomial function 
\[
P_n \colon \{ 0, 1\}^n \mapsto \{ 0,1\}
\] 
which takes a base-2 expansion of an integer $m$ to 1 iff $m$ is prime. First construct the function $R(l,m)$ which gives 1 iff $m$ is not divisible by $l$. $R$ can be constructed by using the Boolean function for multiplication of two integers. Have to find explicit formulas for multiplication. Then multiply over all $l$ whose leading digit is at the $d$-th place with $d <n/2$. Analyze this function to explore the structure of the solution set. Also it can be used to construct a prime factorization Boolean formula for an arbitrary positive integer. 

\subsection{Stirling polynomials and Hasse-Weil zeta functions}

Construct analogues of the Stirling polynomial expansion of Riemann zeta function to other Hasse-Weil zeta functions. Use Boolean function $N(V,p,n)$  and Boolean prime-facorization formula to obtain formulas for the coefficients $a_n$ in 
\[
\sum_{n \geq 1} \frac{a_n}{n^s}.
\]
 Use the Stirling polynomial expansion for $\frac{1}{n^s}$ and sum over $n$ to construct analogues of Stirling polynomials for the variety $V$. 
 
 See if the resulting formulas have positivity properties or if they yield an analytic continuation. Can also try using $k$-th generalized Stirling polynomials obtained from elementary symmetric functions in $n^k$ and their $q$-analogues. 
 

\subsection{Formulas for Riemann Zeta Zeros}

Express the Chebyshev function in Von Mangoldt's explicit prime-counting formula as a function of real number expressed in base-2 using the prime number characteristic Boolean polynomial function. Then after subtracting and dividing by higher-order terms, and substituting $x \mapsto e^t$, apply 
\[
\lim_{N\rightarrow \infty }\frac{1}{N}\int_0^N f(t)e^{-\rho i t}\, dt
\]
to see if formulas can be obtained to determine which values of $\rho$ make the above limit non-zero, or more specifically non-zero of a certain form depending on $\rho$. Would have to find formulas for $\log(x)$ as a function of $x$ in base-2, possibly by using $\log_2$ and repeated squaring. Would also have to do the same for $\cos$ and $\sin$, perhaps using their product formulas applied to the fractional part of $x$. If so, take such formulas and see if the Stirling polynomial series for $\zeta(s)$ can be obtained from the factored formulas for $\zeta(s)$. 

Do similar for Weil conjectures by applying Perron's formula to logarithmic derivative of local Euler factor.

\subsection{Explicit bijective proof of $\theta_3$ functional equation}
Find explicit bijective formulas of Fourier series of $x^n$ using 
\[
x=\arctan(\frac{\sin(x)}{\cos(x)}).
\]
Then use this to find bijective formula for Poisson summation applied to $e^{-\pi x^2}$ to obtain bijective proof of functional equation for $\theta_3(x)$. See if there are analogues of this for modular forms coming from other varieties in terms of the base-2 data of the coefficients in their defining equations. Do the same for the Poisson summation identity 
\[
\sum_{n=-\infty}^\infty \frac{1}{(a+ 2 \pi i n)^s} = \frac{1}{\Gamma(s)}\sum_{n=1}^\infty n^{s-1} e^{-an}
\]
used in our proof of the functional equation of Riemann zeta using the vanishing of a certain contour integral of the polylogarithm.

 \end{document}